\documentclass[11pt]{amsart}

\usepackage[T1]{fontenc}
\usepackage{textcase}
\usepackage{orcidlink}

\usepackage[margin=30mm]{geometry}
\usepackage{mathpazo}
\usepackage{amssymb}
\usepackage{graphicx}
\usepackage{subcaption}
\numberwithin{equation}{section}
\usepackage{hyperref}
\usepackage{cleveref}
\usepackage{thmtools}

\newcommand{\RR}{\mathbb{R}}
\newcommand{\NN}{\mathbb{N}}
\newcommand{\calC}{\mathcal{C}}
\newcommand{\calD}{\mathcal{D}}
\newcommand{\calJ}{\mathcal{J}}
\newcommand{\calS}{\mathcal{S}}
\newcommand{\calT}{\mathcal{T}}
\newcommand{\frR}{\mathfrak{R}}
\newcommand{\frS}{\mathfrak{S}}
\newcommand{\frs}{\mathfrak{s}}

\newcommand{\upi}{\mathrm{i}}
\newcommand{\upL}{\mathrm{L}}
\newcommand{\upR}{\mathrm{R}}
\newcommand{\Prj}{\mathbb{P}}

\DeclareMathOperator{\Lip}{Lip}
\DeclareMathOperator{\Dist}{Dist}
\DeclareMathOperator{\rank}{rank}

\newcommand{\Min}{\mathrm{min}}
\newcommand{\Mid}{\mathrm{mid}}
\newcommand{\Max}{\mathrm{max}}
\newcommand{\from}{\colon}
\newcommand{\SL}{\mathrm{SL}}
\newcommand{\GL}{\mathrm{GL}}
\newcommand{\Id}{\mathrm{Id}}
\newcommand{\col}{\mathrm{col}}

\newcommand{\dd}{\mathop{}\!\mathrm{d}}

\newtheorem{theorem}[subsection]{Theorem}
\newtheorem{corollary}[subsection]{Corollary}
\newtheorem{lemma}[subsection]{Lemma}
\newtheorem{proposition}[subsection]{Proposition}
\newtheorem{definition}[subsection]{Definition}

\theoremstyle{remark}
\newtheorem{remark}[subsection]{Remark}

\numberwithin{figure}{section}
\makeatletter
\let\c@equation=\c@subsection
\let\c@figure=\c@subsection
\makeatother

\usepackage[style=alphabetic,giveninits=true,url=false]{biblatex}
\DeclareFieldFormat{title}{\mkbibquote{#1}}
\DeclareFieldFormat[online]{date}{Preprint (#1)}
\AtEveryBibitem{\clearfield{issn}}

\begin{document}
\title[Rauzy and Sierpiński gaskets and the Question Mark function]{Rauzy and Sierpiński gaskets and the Question Mark Function}

\author[Gadre]{Vaibhav Gadre \orcidlink{0000-0003-4222-9551}}
\address[Vaibhav Gadre]{
  School of Mathematics and Statistics\\
  University of Glasgow\\
  University Place, Glasgow, G12 8QQ, UK. 
  }
\email{vaibhav.gadre@glasgow.ac.uk}

\author[Gutiérrez-Romo]{Rodolfo Gutiérrez-Romo \orcidlink{0000-0002-5446-6602}}
\address[Rodolfo Gutiérrez-Romo]{
        Departamento de Ingeniería Matemática \& Centro de Modelamiento Matemático, CNRS-IRL 2807, Universidad de Chile, Beauchef 851, Santiago, Chile. 
        }
\email{g-r@rodol.fo}


\addtolength{\skip\footins}{0pt minus 4pt}

\begin{abstract}
Arnoux--Starosta proved that the Rauzy gasket is naturally homeomorphic to the Sierpiński gasket. 
For the gaskets in the 2-simplex, the homeomorphism, when restricted to the sides of the simplex, coincides with the Minkowski Question Mark function, and thus can be thought of as an extension of the Question Mark. In this article, we prove that the homeomorphism between these two gaskets in any dimension satisfies a uniformity property, namely, its restriction to any primitive face agrees with the homeomorphism between these gaskets in dimension one less, up to a uniformly bi-Lipschitz reparameterisation of the face. 
Our results also extend to face-homeomorphisms of a natural family of gaskets that interpolate between the two.
\end{abstract}

\maketitle

\section{Introduction}
\label{s:intro}

Rauzy gaskets, also known as Levitt--Yoccoz gaskets, are limit sets in the standard closed simplex $\Delta^d \subset \RR^{d+1}$ (with $d \geqslant 2$) that arise from the projective action of the monoid $\upR_d$ generated by the $(d+1)$ parabolic matrices $(A_i)_{i=1}^{d+1}$ in $\SL(d+1,\RR)$, given by 
\begin{equation}
\label{Eq: generators of the Rauzy monoid}
A_i (e_i) = e_i \qquad \mbox{and} \qquad A_i (e_j) = e_j + e_i \text{ for $j \neq i$.}
\end{equation}
We denote these sets by $\frR_d$. 

The Rauzy gasket $\frR_2$ in the 2-simplex arises in many different contexts. For example, it arises as the set of parameters for a certain locus of minimal measured foliations on a non-orientable genus-three surface, and also as the set of parameters for the chaotic locus in Novikov's problem for electron motion. See \cites{Del-Dyn}[Introduction]{Avi-Hub-Skr}[Introduction]{DeL26} for details. This set was independently discovered by several people \cite{Mee,Arn-Rau,Lev,Del-Dyn}. We refer the reader to \cite{DeL26} for historical accounts.

The Rauzy gaskets $\frR_d$ for $d \geqslant 3$ were also independently discovered as natural generalisations of $\frR_2$. See \cites{DeL08,Arn-Sta}.

Recall that the distortion $\Dist(F)$ of a diffeomorphism $F$ is the supremum of ratios of Jacobian determinants at two points. For any non-negative integer $n$, the distortion of the projective linear map induced by $A_1^n$ is exactly $(n + 1)^{d+1}$, so this quantity is unbounded over the Rauzy monoid.
In contrast, we show that the distortions of the projective actions restricted to their primitive faces (as described below) are uniformly bounded over $\upR_d$.

Let $\Delta = \Delta^d$ and let $\Delta_\delta$ denote the $(d-1)$-dimensional face opposite vertex $e_\delta$ of $\Delta$.
We fix standard (isometric) identifications $F_\delta \from \Delta^{d-1} \to \Delta_\delta$.

Let $M$ be a matrix in $\upR_d$ different from the identity.
Let $\Prj M \from \Delta \to \Delta$ denote the induced projective linear map. 
Suppose that $M$ can be expressed as a product of the parabolic generators $(A_i)_{i = 1}^{d + 1}$ ending in $A_\delta$; since the monoid is free (see \Cref{lem: free}), such a $\delta$ is unique. 
We call the $(d-1)$-dimensional simplex $\Prj M (\Delta_\delta)$ the \emph{primitive face of $\Prj M (\Delta)$} and denote it by $\Delta_M$.
We thus obtain a diffeomorphism $p_M = \Prj M \circ F_\delta \from \Delta^{d-1} \to \Delta_M$.
Let $a_M \from \Delta_\delta \to \Delta_M$ be the affine map that takes the vertex $e_i$ of $\Delta_\delta$ to the vertex $\Prj M (e_i)$ of $\Delta_M$. More precisely, $a_M$ is the restriction of the linear map $e_i \mapsto Me_i / |Me_i|$ to $\Delta_\delta$. Let $\alpha_M \from \Delta^{d-1} \to \Delta_M$ be the affine map given by the composition $a_M \circ F_\delta$. 

Our main theorem is the following.

\begin{theorem}
\label{thm: biLip}
Suppose that $M$ is a matrix in $\upR_d$ not the identity.
Then the composition $p_M^{-1} \circ \alpha_M \from \Delta^{d-1} \to \Delta^{d-1}$ is a bi-Lipschitz diffeomorphism. 
The Lipschitz constant satisfies
\[
    \Lip(p_M^{-1} \circ \alpha_M) = \Lip(\alpha_M^{-1} \circ p_M) < 2
\]
for the $\ell^1$ norm. 
Moreover, the supremum of these Lipschitz constants over $M \in \upR_d - \{\Id\}$ is $2$.

We also have 
\[
    \Dist(p_M^{-1} \circ \alpha_M) = \Dist(\alpha_M^{-1} \circ p_M) = \Lip(p_M^{-1} \circ \alpha_M)^d = \Lip(\alpha_M^{-1} \circ p_M)^d < 2^d.
\]
\qedhere
\end{theorem}

\begin{remark}
Primitive faces of the usual Rauzy gasket $\frR_2$ in the 2-simplex are intervals. 
If we parameterise the faces by the unit interval, then we obtain that for any matrix $M$ in $\upR_2$ the maps $p^{-1}_M \circ \alpha_M$ of the $1$-simplex are Möbius. 
See \Cref{cor: Möbius}.
\end{remark}

\subsection{Rauzy--Sierpiński homeomorphisms as extensions of the Question Mark}
The Question Mark $Q$, defined by Minkowski in 1904 in \cite{Min}, is a homeomorphism of the unit interval (and, by extension, of $S^1 = \RR \cup \{\infty\}$) that converts the Farey interpolation of rational numbers into the dyadic interpolation. To be precise, $Q$ is the unique homeomorphism such that $Q(0) = 0$, $Q(1)=1$, and
\[
Q \left( \frac{p+r}{q+s} \right) = \frac{Q(p/q) + Q(r/s)}{2},
\]
if $p/q$ and $r/s$ are neighbours in the Farey graph, that is, $p, q, r, s$ are non-negative integers with $p \leqslant q$, $r \leqslant s$ and $qr - sp = 1$.
Denjoy observed in \cite{Den} that, as a consequence, $Q$ converts continued-fraction expansions to dyadic expansions. 

The Question Mark is a Hölder-continuous (with exponent $\log (2)/(2 \log (\phi))$, where $\phi$ is the golden ratio; see \cite{Sal}) non-quasisymmetric homeomorphism that pushes the Lebesgue measure forward to a singular measure.

We consider the two ways below in which the unit interval is the limit set of a 2-generated monoid. 
It arises as a parabolic limit set of the monoid in $\SL(2,\RR)$ generated by the standard upper and lower triangular elementary matrices.
It also arises as a hyperbolic limit set through Bernoulli convolutions with parameter $1/2$. 
The Question Mark function interpolates between these descriptions as the cumulative distribution function $\int_0^x\dd\nu$ of the singular stationary measure $\nu$ that arises from the nearest neighbour random walk on the parabolic monoid. 
The singularity of the Question Mark is an instance of the strong singularity (that cannot be straightened by quasisymmetries) of stationary measures arising from random walks on non-uniform lattices in $\SL(2, \RR)$.
See \cites{Gui-LeJ}[Theorem 1.1]{Aze-Gad}. 

In conformal dynamics, McMullen proved that the Jordan curve arising from the conformal welding of the Question Mark function is universal in a certain sense to a large class of parabolic Julia sets. 
McMullen derived the conformal universality by proving the universality of the Question Mark to topological conjugacies between (geometrically finite) parabolic and hyperbolic dynamics on the circle. 
See \cite[Theorem 1.5]{McM}.

It is logical to consider analogous $(d+1)$-generated monoids in dimension $d$. 
The Rauzy gaskets arise as limit sets in $
\Delta^d$ for the Rauzy monoid $\upR_d$ generated by parabolic generators in \Cref{Eq: generators of the Rauzy monoid}. 
The Sierpiński gaskets $\frS_d$ arise as limit sets in $
\Delta^d$ for the (standard) contracting Euclidean similarities $\sigma_i$, where $\sigma_i$ fixes $e_i$ and contracts each edge $[e_i, e_j]$ by half.
Arnoux--Starosta proved that there is a natural homeomorphism $Q_2$ from the Rauzy gasket $\frR_2$ to the standard (simplicial) Sierpiński gasket $\frS_2$ that matches symbolic addresses. 
See \cite[Section 4]{Arn-Sta}. This proof easily extends to $d \geqslant 3$ by using the $\ell^1$ norm for the contraction estimates, showing the existence of a homeomorphism $Q_d \from \frR_d \to \frS_d$ defined by matching the respective symbolic codings.

Arnoux--Starosta also show that the Rauzy-to-Sierpiński homeomorphism $Q_2 \from \frR_2 \to \frS_2$ in the 2-simplex is a natural generalisation of the Question Mark function. 
Indeed, its restriction to any of the three sides of the standard simplex in $\RR^3$, with the sides parameterised by the unit interval (using the slope), is precisely the Question Mark function.
In fact, the Rauzy and Sierpiński gaskets in dimension one can be thought of as the interval and the Arnoux--Starosta homeomorphism as the Question Mark $Q$ (that is, $Q_1 = Q$).
The Rauzy-to-Sierpiński homeomorphisms $Q_d$ thus extend the parabolic-to-hyperbolic mediation in dimension one to specific parabolic-to-hyperbolic (in fact, by Euclidean similarities) mediations in dimension two and higher. 
We remark that this is not the only higher-dimensional extension of $Q$; see \cite{Bea-Gar,Pan,Gar-McD} for different versions.

We leverage \Cref{thm: biLip} to prove that the natural homeomorphism $Q_d \from \frR_d \to \frS_d$, when restricted to primitive faces, resembles, in a strong uniform sense, the same homeomorphism $Q_{d-1}$ in one less dimension. 

Let $M$ be a matrix in $\upR_d$ ending in the generator $A_\delta$. 
By straightforward composition of projective linear maps, it follows that $\Delta_M \cap \frR_d = p_M (\frR_{d-1})$.

We similarly define primitive faces for simplices in the Sierpiński gasket $\frS_d$. 
Observe that the image $Q_d(\Delta_M \cap \frR_d)$ is contained in the $(d-1)$-simplex spanned by $(Q_d(\Prj M (e_i))_{i \neq \delta}$. 
We call this simplex the \emph{primitive face for $\frS_d$ corresponding to $M$}.
We denote this simplex by $\Delta^\frs_M$.

Let $a^\frs_M \from \Delta_\delta \to \Delta_M^\frs$ be the affine map sending the vertices of $\Delta_\delta$ to the corresponding vertices of $\Delta^\frs_M$. 
By definition of the Sierpiński gasket, the map $a^\frs_M$ is a Euclidean similarity. 
We thus obtain the Euclidean similarity $\alpha^\frs_M = a^\frs_M \circ F_\delta\from \Delta^{d-1} \to \Delta^\frs_M$.
We \emph{normalise the restriction of $Q_d$ to $\Delta_M$} by the affine maps. 
We define the normalised restriction by 
\[
(\alpha^\frs_M)^{-1} \circ Q_d \circ \alpha_M.
\]
We will compare $(\alpha^\frs_M)^{-1} \circ Q_d \circ \alpha_M$ with $Q_{d-1}$.

Since $Q_d$ matches symbolic addresses of $\frR_d$ and $\frS_d$, it conjugates $\Prj A_i$ with the Euclidean similarity $\sigma_i$, in a way that is compatible with restrictions to faces. It follows that the map $(\alpha^\frs_M)^{-1} \circ Q_d \circ p_M \from \frR_{d-1} \to \frS_{d-1}$ satisfies
\begin{equation}
    \label{eq: face compatibility}
    (\alpha^\frs_M)^{-1} \circ Q_d \circ p_M = Q_{d-1}.
\end{equation}

Thus, on the domain $\alpha_M^{-1}(\Delta_M \cap \frR_d)$, we obtain
\begin{equation}
\label{Eq: compatibility}
(\alpha^\frs_M)^{-1} \circ Q_d \circ \alpha_M  = Q_{d-1} \circ p_M^{-1} \circ \alpha_M.
\end{equation}

Using \Cref{Eq: compatibility} and \Cref{thm: biLip} we obtain the following.

\begin{theorem}
\label{thm:main}
Suppose that $\frR_d$ and $\frS_d$ are the Rauzy and Sierpiński gaskets in the standard simplex $\Delta^d$ in $\RR^{d+1}$ for $d \geqslant 2$. 
Suppose that $M$ is a matrix in the Rauzy monoid $\upR_d$ different from the identity. 
Let $\Delta_M$ be the primitive face of $\Prj M (\Delta)$.
Then the normalised restriction of $Q_d$ to $\Delta_M \cap \frR_d$ equals $Q_{d-1} \circ p_M^{-1} \circ \alpha_M$, where the map $p_M^{-1} \circ \alpha_M \from \Delta^{d-1} \to \Delta^{d-1}$ is a bi-Lipschitz diffeomorphism. The Lipschitz constant satisfies 
\[
    \Lip(p_M^{-1} \circ \alpha_M) = \Lip(\alpha_M^{-1} \circ p_M) < 2
\]
for the $\ell^1$ norm.
\end{theorem}

Our proofs of \Cref{thm: biLip} and \Cref{thm:main} boil down to a balancedness property (along faces), stated in \Cref{prop:balanced_midpoints}, for the Rauzy monoid $\upR_d$.
In \Cref{sec:applications}, we apply the balancedness property to derive further properties for $\upR_d$. 

Recently, Espigule studied a natural $1$-parameter family of projective gaskets, originally introduced by De Leo \cite[Example 2.3]{DeL15}, interpolating between the Sierpiński and Rauzy gaskets. 
See \cite[Section 2.1.2]{Esp}.
We denote the interpolation gaskets by $\frR^{(t)}_d$. By matching symbolic addresses, we obtain a homeomorphism $Q^{(t)}_d \from \frR^{(t)}_d \to \frS_d$; note that $Q^{(0)}_d$ is the identity. For $t < 1$ and $d = 2$, the homeomorphism is explicitly constructed by Espigule in \cite[Corollary 2.7]{Esp}. The proof follows almost verbatim for $t < 1$ and $d \neq 2$, provided we use the $\ell^1$ norm for the contraction estimates.
When $d = 1$, these maps interpolate between the identity and the standard Question Mark $Q = Q_1^{(1)}$.
We verify by a simple calculation in \Cref{sec: interpolations} that these are the same interpolations as in \cite{Gia-Iso,Deg-Iso-Kna}.

We show that our main results, namely \Cref{thm: biLip} and \Cref{thm:main}, extend to these interpolations through an extension of the balancedness property.
Furthermore, we obtain explicit constants in these results, showing that the behaviour becomes more conformal as the interpolation approaches the Sierpiński gasket.

\begin{figure}
    \centering
    \begin{subfigure}[c]{0.4\textwidth}
        \centering
        \includegraphics[height=5cm]{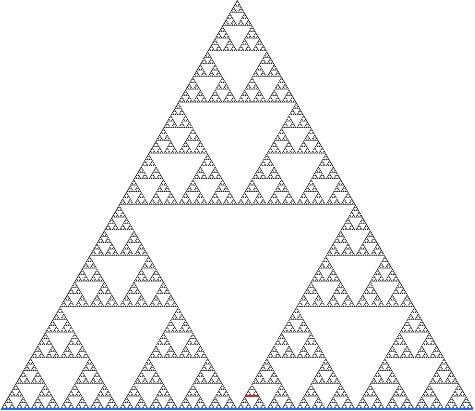}
        \caption{The Sierpiński gasket.}
        \label{fig: Sierpinski}
    \end{subfigure}\hfill
    \begin{subfigure}[c]{0.58\textwidth}
        \centering
        \includegraphics[height=5cm]{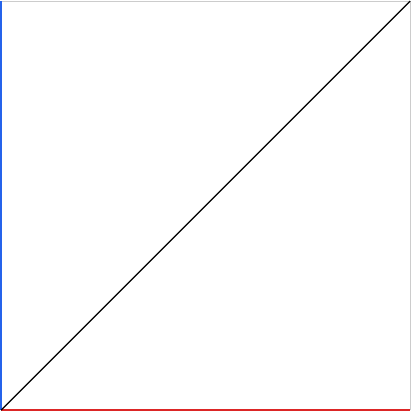}
        \caption{The maps $Q_1^{(0)} = \Id$ and $Q_1^{(0)} \circ g_M = \Id$.}
        \label{fig: Sierpinski plot}
    \end{subfigure}
    \begin{subfigure}[c]{0.4\textwidth}
        \centering
        \includegraphics[height=5cm]{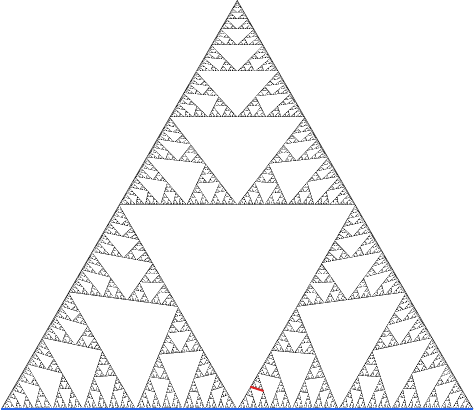}
        \caption{The gasket for $t = 1/2$.}
        \label{fig: interpolation}
    \end{subfigure}\hfill
    \begin{subfigure}[c]{0.58\textwidth}
        \centering
        \includegraphics[height=5cm]{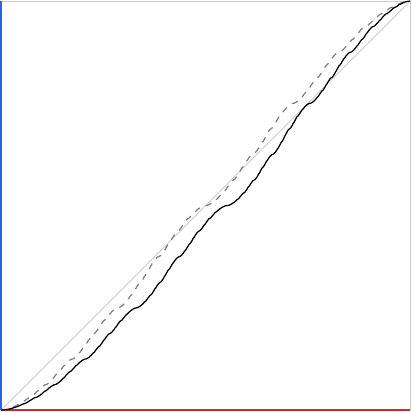}
        \caption{The maps $Q_1^{(1/2)}$ and $Q_1^{(1/2)} \circ g_M$.}
        \label{fig: interpolation plot}
    \end{subfigure}
    \begin{subfigure}[c]{0.4\textwidth}
        \centering
        \includegraphics[height=5cm]{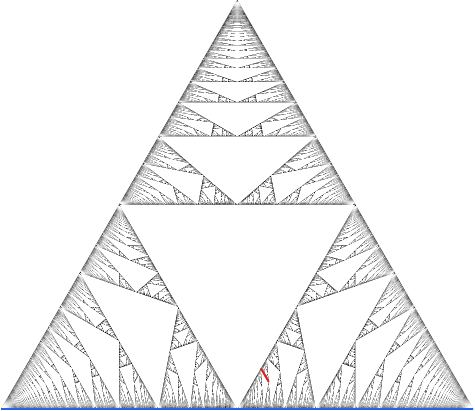}
        \caption{The Rauzy gasket.}
        \label{fig: Rauzy}
    \end{subfigure}\hfill
    \begin{subfigure}[c]{0.58\textwidth}
        \centering
        \includegraphics[height=5cm]{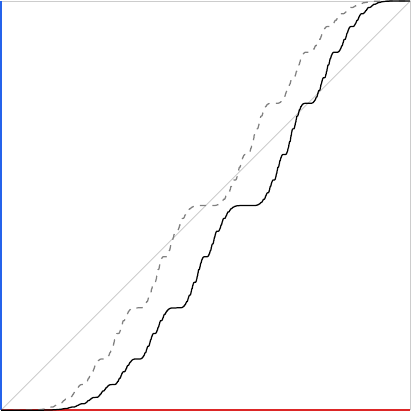}
        \caption{The maps $Q_1^{(1)} = Q$ and $Q_1^{(1)} \circ g_M = Q \circ g_M$.}
        \label{fig: Rauzy plot}
    \end{subfigure}
    \caption{Gaskets and the maps on a primitive face.}
    \label{fig: Question Mark}
\end{figure}

\Cref{fig: Question Mark} shows the family of gaskets along the interpolation for $d = 2$. 
\Cref{fig: Sierpinski} shows the Sierpiński gasket, which arises from the interpolation parameter $t$ being zero.
\Cref{fig: Rauzy} shows the Rauzy gasket arising from $t$ being one. 
\Cref{fig: interpolation} shows the gasket with interpolation parameter $t=1/2$. In each case, the side $\Delta_3$ of the standard $2$-simplex opposite the vertex $e_3$ is shown in blue. Letting $M = A_2^{(t)} (A_1^{(t)})^3 A_3^{(t)}$, the segment $\Delta_M$ is shown in red.

Defining $\iota \from [0, 1] \to \Delta^1$ by $\iota(w) = (1 - w)e_1 + we_2$, we may plot the function $p_M^{-1} \circ \alpha_M$ via $g_M \from [0, 1] \to [0, 1]$ given by $g_M = \iota^{-1} \circ p_M^{-1} \circ \alpha_M \circ \iota$. We have that $g_M$ is a Möbius map (see \Cref{cor: Möbius}). \Cref{fig: Sierpinski plot,fig: interpolation plot,fig: Rauzy plot} show $Q_1^{(t)}$ (as a dashed curve), $Q_1^{(t)} \circ g_M$ (as a dark solid curve) and the identity (as a light solid curve) for $t = 0$, $t = 1/2$ and $t = 1$, respectively. The axes are depicted as blue and red, matching the colours of the highlighted edges of the respective gaskets. Observe that the graph for the interpolation is closer to conformal than the graph for the Rauzy gasket.

For $0 < t \leqslant 1$, the maps $Q_1^{(t)}$ on the interval have one more similarity with the Question Mark $Q = Q_1^{(1)}$. 
Being distribution functions for analogous stationary measures, they are known to be singular.
See \cite[Remark 3.2]{Deg-Iso-Kna}.

\subsection{Outline of the paper}
In \Cref{sec:projective}, we develop more general theory for the restriction to faces of the projective action of an invertible non-negative matrix. In particular, we compute the Lipschitz constant and the distortion for the face maps.
In \Cref{sec:properties_Rauzy_monoid}, we now specialise to the Rauzy monoid and prove the necessary balancedness property for midpoints, namely \Cref{prop:balanced_midpoints}.
In \Cref{sec:applications}, we work out further applications of the balancedness property. 
Specifically, we obtain more quantitative information about what the matrices in the Rauzy monoid look like when they become unbalanced; see \Cref{cor:all_but_one}. 
We also state a counting result for the number of balanced matrices in a Rauzy monoid with quantitative control on the balancing constant; see \Cref{prop:balanced}.
In \Cref{sec:Rauzy-Sierpiński_homeo_faces}, we reduce the proof of \Cref{thm:main} to \Cref{thm: biLip} by analysing the action of the face maps.
In \Cref{sec: interpolations}, we consider a family of interpolations between the Rauzy and Sierpiński gaskets and extend the results of the previous sections to these interpolations. 
In particular, we state a more general version of \Cref{thm: biLip} as \Cref{thm: biLip interpolation}, which holds for the interpolations. We finally prove \Cref{thm: biLip interpolation} in \Cref{sec: proof} as a consequence of the theory developed in \Cref{sec:projective} and the balancedness property in \Cref{prop:balanced_midpoints}.

\section{Projective linear maps}
\label{sec:projective}

In this section we relate the column norms (for the $\ell^1$ norm) of an invertible non-negative matrix to the Lipschitz constant of the restriction to a face of its projective action on the standard simplex; see \Cref{lem: Lipschitz constant}.
Similarly, we relate them also to the distortion of the face maps; see \Cref{lem: distortion}.

Suppose that $d \geqslant 2$ is an integer.
Suppose that $(e_1, \dotsc, e_{d+1}) $ is the standard basis for $\RR^{d+1}$.
Let $(w_1, \dotsc, w_{d+1})$ be the standard co-ordinates with respect to the basis.
The standard simplex in $\RR^{d+1}$ is given by 
\[
\Delta^d = \{ (w_1, \dotsc, w_{d+1}) \,:\, \text{$w_1 + \dotsb + w_{d+1} = 1$ and all $w_i \geqslant 0$ for each $i$} \}.
\]
We denote the face of $\Delta^d$ opposite $e_\delta$ by $\Delta_\delta$.

We define the $\ell^1$ norm of any vector $v = (v_1, \dotsc, v_{d+1}) \in \RR^{d+1}$ in co-ordinates by 
\[
| v | = |v_1| + \dotsb + |v_{d+1}|.
\]

Suppose that $M$ is an invertible non-negative matrix in $\GL(d + 1, \RR)$. 
We define the projective linear map $\Prj M \from \Delta^d \to \Delta^d$ by $\Prj M(x) = Mx / |Mx|$. 
Observe that $\Prj M$ is a diffeomorphism from $\Delta^d$ onto its image.

Fix $\delta \in \{1, \dotsc, d + 1\}$ and let $\Delta_\delta$ be the face of $\Delta^d$ opposite vertex $e_\delta$.
Let $\Delta_{\delta,M} = \Prj M(\Delta_\delta)$. We define $a_{\delta,M} \from \Delta_\delta \to \Delta_{\delta,M}$ as the restriction of the linear map satisfying $e_i \mapsto M e_i / |M e_i|$, for each $i \neq \delta$, to $\Delta_\delta$.
Observe that the map $a_{\delta,M}^{-1} \circ \Prj M \from \Delta_\delta \to \Delta_\delta$ is the projective linear map induced by $M$, normalised back so its image is $\Delta_\delta$.
Thus, it is a self-diffeomorphism of the sub-simplex $\Delta_\delta$ of $\Delta^d$.
As in the introduction, we also define $p_{\delta,M} = \Prj M \circ F_\delta \from \Delta^{d-1} \to \Delta_{\delta,M}$ and $\alpha_{\delta,M} = a_{\delta,M} \circ F_\delta \from \Delta^{d-1} \to \Delta_{\delta,M}$, where $F_\delta \from \Delta^{d-1} \to \Delta_\delta$ is an isometric identification of $\Delta_\delta$ with the standard $(d-1)$-simplex.

We denote the $i$-th column of $M$ by $\col_i(M)$.

\begin{lemma}
\label{lem: formula_face_maps}
    Let $M \in \GL(d + 1, \RR)$ be a non-negative matrix. Let $c_i = \col_i (M)$.
    
    Suppose that $x$ is a point of $\Delta_\delta$ expressed in barycentric co-ordinates as $x = \sum_{i \neq \delta} w_i e_i$.

        Then we have the following.
    \begin{align*}
        a_{\delta,M}^{-1} \circ \Prj M(x) &= \left(\sum_{i \neq \delta} |c_i| w_i \right)^{-1} \cdot \left( \sum_{i \neq \delta} |c_i| w_i e_i\right) \\
        (\Prj M)^{-1} \circ a_{\delta,M}(x) &= \left(\sum_{i \neq \delta} \frac{w_i}{|c_i|}\right)^{-1} \cdot \left(\sum_{i \neq \delta} \frac{w_i}{|c_i|} e_i\right).
    \end{align*}
\end{lemma}

\begin{proof}
Observe that
\begin{align*}
        \Prj M(x) &= \frac{M x}{|M x|} = \left|\sum_{i \neq \delta} w_i M e_i\right|^{-1}\left(\sum_{i \neq \delta} w_i M e_i\right) \\
        &= \left|\sum_{i \neq \delta} w_i c_i\right|^{-1}\left(\sum_{i \neq \delta} w_i c_i\right) \\
        &= \left(\sum_{i \neq \delta} |c_i| w_i\right)^{-1} \cdot \left(\sum_{i \neq \delta} w_i c_i\right).
    \end{align*}

Note that $a_{\delta,M}^{-1}$ is a restriction of a linear map that takes $c_i/|c_i|$ to $e_i$.
Using this, we get
\[
        a_{\delta,M}^{-1} \circ \Prj M(x) = \left(\sum_{i \neq \delta} |c_i| w_i\right)^{-1} \cdot \left(\sum_{i \neq \delta} w_i a_{\delta,M}^{-1}(c_i)\right) = \left(\sum_{i \neq \delta} |c_i| w_i\right)^{-1} \cdot \left(\sum_{i \neq \delta} |c_i| w_i e_i\right),
\]
which gives us the first equality.

The second formula follows from the first by taking inverses. 
\end{proof}

Let $I = [0,1]$ be the unit interval. We may identify $I$ and $\Delta^1$ via the map $\iota \from [0, 1] \to \Delta^1$ given by $\iota(w) = (1 - w)e_1 + we_2$.

\begin{corollary}
\label{cor: Möbius}
Suppose that $M$ is a non-negative matrix in $\GL(3, \RR)$.
Then, the composition $g_M = \iota^{-1} \circ p_{3,M}^{-1} \circ \alpha_{3,M} \circ \iota \from [0, 1] \to [0, 1]$ is the Möbius map
\[
    g_M(w) = \frac{|c_1| w}{(|c_1| - |c_2|)w + |c_2|} = \frac{w}{(1 - \rho_M)w + \rho_M},
\]
where $\rho_M = |c_2|/|c_1|$.
\end{corollary}

\begin{proof}
    By \Cref{lem: formula_face_maps}, we obtain 
    \[
    (\Prj M)^{-1} \circ a_{3,M} \circ F_3 \circ \iota(w) =  \frac{(1 - w) e_1 / |c_1| + w e_2 / |c_2|}{(1 - w) / |c_1| + w / |c_2|}.
    \]
    It follows that 
    \begin{align*}
        g_M(w) &= 1 - \frac{(1 - w) / |c_1|}{(1 - w) / |c_1| + w / |c_2|} = \frac{w / |c_2|}{(1 - w) / |c_1| + w / |c_2|} \\
        &= \frac{|c_1| w}{|c_2|(1 - w) + |c_1|w}  = \frac{|c_1| w}{(|c_1| - |c_2|)w + |c_2|} = \frac{w}{(1 - \rho_M)w + \rho_M},
    \end{align*}
    which is a Möbius map since $\rho_M \neq 0$.
\end{proof}

\begin{lemma} \label{lem: Lipschitz constant}
    Suppose that $M$ is a non-negative matrix in $\GL(d + 1, \RR)$. 
    Then, the Lipschitz constant of $\alpha^{-1}_{\delta,M} \circ p_{\delta,M}$ (and its inverse) is given by 
    \[
        \Lip\left(\alpha_{\delta,M}^{-1} \circ p_{\delta,M}\right) = \Lip\left(p_{\delta,M}^{-1} \circ \alpha_{\delta,M}\right) = \frac{\max_{i \neq \delta} |c_i|}{\min_{i \neq \delta} |c_i|}.
    \]
\end{lemma}

\begin{proof}
    It is a standard computation that the right-hand side is an upper bound for the Lipschitz constant. 
    We present it here as a special case of \cite[Lemma 3.6 i)]{Kun} where Künsch shows the bound for general probability densities. We recall Künsch's bound below. 

        Let $(X, \Sigma, \mu)$ be a measure space. Let $\calD$ be the space of densities on $(X, \Sigma, \mu)$, that is,
    \[
        \calD = \left\{f \in \upL^1(X, \mu) \, :\, f \geqslant 0 \text{ and } \int_X f \dd\mu = 1\right\}.
    \]
    Let $b$ be a function in $\upL^\infty(X, \mu)$ that has a positive essential infimum.
    Define the associated Bayes operator $B \from \calD \to \calD$ by
    \[
        B(f) = \left(\int_X b f\dd\mu\right)^{-1} \cdot bf.
    \]

        A direct consequence of \cite[Lemma 3.6 i)]{Kun} is the following.
    \[
        \Lip(B) \leqslant \left(\inf_{f \in \calD} \int_X b f\dd\mu\right)^{-1} \cdot \|b\|_\infty.
    \]
    
    In our case, we take $X$ to be those $i$ in $\{ 1, \dots, d+1\}$ such that $i \neq \delta$. 
    We choose $\mu$ to be the counting measure. 
    Then we obtain the identification
    \[
        \calD = \left\{(w_i)_{i \neq \delta} \, : \, w_i \geqslant 0 \text{ and } \sum_{i \neq \delta} w_i = 1\right\}.
    \]

        We use as $b$ the function $b(i) = |c_i|$ for $i \in \{1, \dotsc, d+1 \} - \{\delta\}$.
    Note that we have
    \[
        \|b\|_\infty = \max_{i \neq \delta} |c_i| \qquad \text{and} \qquad \int_X b f\dd\mu = \sum_{i \neq \delta} |c_i| w_i.
    \]
    By \Cref{lem: formula_face_maps}, we obtain
    \[
        B(f) = a_{\delta,M}^{-1} \circ \Prj M(x),
    \]
    where $x \in \Delta_\delta$ is expressed as $f = (w_i)_{i \neq \delta}$ in barycentric co-ordinates.
    
        Note that
    \[
        \inf_{f \in \calD} \int_X b f\dd\mu = \min_{i \neq \delta} |c_i|,
    \]
    from which we obtain the desired upper bound.
    
        We now show that the bound is attained. Let $r, s \neq \delta$ be such that
    \[
        |c_r| = \min_{i \neq \delta} |c_i| \qquad \text{and} \qquad |c_s| = \max_{i \neq \delta} |c_i|.
    \]
    Since $d \geqslant 2$, we may assume that $r \neq s$.

        Set
    \[
        v_n = \left(1 - \frac{1}{n}\right)e_r + \frac{1}{n}e_s \in \Delta_\delta.
    \]
    Then we get
    \[
        a_{\delta,M}^{-1} \circ \Prj M(e_r) = e_r \qquad \text{and} \qquad a_{\delta,M}^{-1} \circ \Prj M(v_n)= \frac{(n - 1)|c_r|e_r + |c_s|e_s}{(n - 1)|c_r| + |c_s|}.
    \]
    Hence,
    \begin{align*}
        |a_{\delta,M}^{-1} \circ \Prj M(e_r) - a_{\delta,M}^{-1} \circ \Prj M(v_n)| &= \left|\frac{|c_s|}{(n - 1)|c_r| + |c_s|}e_r - \frac{|c_s|}{(n - 1)|c_r| + |c_s|}e_s\right| \\
        &= \frac{2|c_s|}{(n - 1)|c_r| + |c_s|}.
    \end{align*}
    On the other hand,
    \[
        |e_r - v_n| = \left|\frac{1}{n}e_r - \frac{1}{n}e_s\right| = \frac{2}{n},
    \]
    so
    \[
        \frac{|a_{\delta,M}^{-1} \circ \Prj M(e_r) - a_{\delta,M}^{-1} \circ \Prj M(v_n)|}{|e_r - v_n|} = \frac{n|c_s|}{(n - 1)|c_r| + |c_s|}.
    \]
    Letting $n \to \infty$, we see that
    \[
        \frac{|a_{\delta,M}^{-1} \circ \Prj M(e_r) - a_{\delta,M}^{-1} \circ \Prj M(v_n)|}{|e_r - v_n|} \to \frac{|c_s|}{|c_r|} = \frac{\max_{i \neq \delta} |c_i|}{\min_{i \neq \delta} |c_i|}.
    \]

    The above computation shows that
    \[
        \Lip(a_{\delta,M}^{-1} \circ \Prj M) = \frac{\max_{i \neq \delta} |c_i|}{\min_{i \neq \delta} |c_i|}.
    \]
    Since $\alpha_{\delta,M}^{-1} \circ p_{\delta,M}$ is obtained from $a_{\delta,M}^{-1} \circ \Prj M$ by a further composition by an isometry, their Lipschitz constants coincide.
    We deduce that
    \[
        \Lip(\alpha_{\delta,M}^{-1} \circ p_{\delta,M}) = \frac{\max_{i \neq \delta} |c_i|}{\min_{i \neq \delta} |c_i|}.
    \]
        Finally, we can replicate the computations for $b = (1/|c_i|)_{i \neq \delta}$ to obtain that
    \[
        \Lip\left(p_{\delta,M}^{-1} \circ \alpha_{\delta,M}\right) = \frac{\max_{i \neq \delta}(1 / |c_i|)}{\min_{i \neq \delta}(1 / |c_i|)} = \frac{\max_{i \neq \delta} |c_i|}{\min_{i \neq \delta} |c_i|}. 
    \]
\end{proof}

\begin{lemma} \label{lem: distortion}
    Suppose that $M$ is a non-negative matrix in $\GL(d + 1, \RR)$. Then, the distortion of $\alpha^{-1}_{\delta,M} \circ p_{\delta,M}$ (and its inverse) is given by
    \[
        \Dist\left(\alpha_{\delta,M}^{-1} \circ p_{\delta,M}\right) = \Dist\left(p_{\delta,M}^{-1} \circ \alpha_{\delta,M}\right) = \left(\frac{\max_{i \neq \delta} |c_i|}{\min_{i \neq \delta} |c_i|}\right)^d.
    \]
\end{lemma}

\begin{proof}
    Let $x \in \Delta_\delta$. 
    By the formula in \cite[Section 8]{Gad}, the Jacobian of $\Prj M \from \Delta_\delta \to \Delta_{\delta,M}$ at the point $x$ is given by
    \[
        \calJ(\Prj M)(x) = \frac{C(M)}{|M x|^{d}},
    \]
    where $C(M)$ is a constant that depends only on $M$.

        Hence, for $y \in \Delta_\delta$ we get
    \[
        \frac{\calJ(\Prj M)(x)}{\calJ(\Prj M)(y)} = \frac{|My|^{d}}{|Mx|^{d}}.
    \]
    Taking the supremum over $x, y \in \Delta_\delta$, we obtain that
    \[
        \Dist(\Prj M) = \left(\frac{\max_{i \neq \delta} |c_i|}{\min_{i \neq \delta} |c_i|}\right)^{d}.
    \]
    Since the distortion of any diffeomorphism matches the distortion of its inverse, it follows that the distortion of $(\Prj M)^{-1} \from \Delta_{\delta,M} \to \Delta_\delta$ also equals this quantity. 

        Finally, note that the maps $\alpha_{\delta,M}^{-1} \circ p_{\delta,M}$ and $p_{\delta,M}^{-1} \circ \alpha_{\delta,M}$ are obtained from either $\Prj M$ or $(\Prj M)^{-1}$ by compositions with isometries or restrictions of linear maps. 
    Hence they also exhibit the same distortion. 
    
\end{proof}

\section{The Rauzy monoid and the Rauzy gasket}
\label{sec:properties_Rauzy_monoid}

By the results of \Cref{sec:projective}, the proof of \Cref{thm: biLip} boils down to estimating ratios of column norms of matrices in the Rauzy monoid. 
We devote this section to this goal.

We set up some more terminology. We denote the midpoints of the edges of $\Delta^d$ in the Euclidean distance by $e_{ij}$ with $i \neq j$. Note that
\[
e_{ij} = \frac{e_i + e_j}{|e_i + e_j|} = \frac{e_i+e_j}{2}.
\]

For $i \neq j$, we set $\col_{ij}(M) = \col_i(M) + \col_j(M)$.

Let $A_i$ be the matrix in $\SL (d+1, \RR)$ with
\[
    \col_j(A_i) = \begin{cases}
        e_j + e_i & j \neq i \\
        e_i & j = i.
    \end{cases}
\]
The Rauzy monoid is the monoid $\upR_d$ generated by matrices $A_1, \dotsc, A_{d+1}$. 

The Rauzy gasket $\frR_d$ is the limit set (or the attractor) in $\Delta^d$ for the projective action of the monoid $\upR_d$. 

\subsection{Balancedness property}

We recall the following standard definition introduced by Kerckhoff in \cite{Ker}.

\begin{definition} \label{Def: balanced}
Suppose that $K > 1$ is a constant. 
We say that a collection $\calC$ of non-zero vectors in $\RR^{d+1}$ is \emph{$K$-balanced} if 
\[
\frac{1}{K} <  \frac{|x|}{|y|} < K,
\]
for any pair of vectors $x, y \in \calC$.

We also say that a matrix is $K$-balanced if its columns, as a collection of vectors, are $K$-balanced.
\end{definition}

We prove the following:

\begin{proposition} 
\label{prop:balanced_midpoints}
Suppose that $M$ is a matrix in $\upR_d$. Then the vectors
\[
    \{\col_{ij}(M) \, : \, \text{$1 \leqslant i, j \leqslant d + 1$ with $i \neq j$}\}
\]
are $2$-balanced.
\end{proposition} 

\begin{proof}
The proof is by induction.
The base case with $M = A_i$ can be checked directly.

Suppose the property holds for $M'$. We consider $M = M' A_\delta$. 
We set $c_i = \col_i(M)$ and $c_{ij} = \col_{ij}(M)$.
We also set $c_i' = \col_i(M')$ and $c_{ij}' = \col_{ij}(M')$.

Note that
\[
    c_i = \begin{cases}
        c_\delta' & i = \delta \\
        c_i' + c_\delta' & i \neq \delta.
    \end{cases}
\]
Hence, for all $i \neq j$ different from $\delta$,
\begin{equation}
    \label{Eq: columns}
    c_{\delta j} = c_j' + 2c_\delta' \quad \text{and} \quad c_{ij} = c_i' + c_j' + 2c_\delta'.
\end{equation}

By \Cref{Eq: columns}, for any $i \neq j$ we obtain
\begin{equation}
\label{Eq: upper_lower}
|c_{ij}| \leqslant |c_{ij}'| + 2|c_\delta'| \qquad \mbox{and} \qquad |c_{ij}| \geqslant |c_{ij}'| + |c_\delta'|.
\end{equation}

Let $p = \max_{i \neq j} (|c_{ij}'|/|c_\delta'|)$ and $q = \min_{i \neq j} (|c_{ij}'|/|c_\delta'|)$. 
By the inductive hypothesis, we have $p/q < 2$.
By \Cref{Eq: upper_lower}, we obtain
\[
\max_{i \neq j} (|c_{ij}|/ |c_\delta'|) \leqslant p+2 \qquad \text{and} \qquad \min_{i \neq j} (|c_{ij}|/|c_\delta'|) \geqslant q+1. 
\]

So it suffices to prove that 
\[
\frac{p+2}{q+1} < 2.
\]

Note that $p/q < 2$ implies $p+2 < 2q+2 = 2 (q+1)$.
Thus the desired inequality holds, and so the proposition follows by induction. \qedhere
\end{proof}

We defer the proof of \Cref{thm: biLip} to \Cref{sec: proof}, where it will follow as a special case of the more general result, \Cref{thm: biLip interpolation}.

\section{Further applications}
\label{sec:applications}

Suppose that $M$ is a matrix in $\upR_d$.
We arrange the columns of $M$ by increasing $\ell^1$ norms.
We denote the set of columns with the smallest norm by $C_\Min$.
We denote the set of the remaining columns by $C_\Mid$. 
We denote by $r_\Max$ the largest column norm in $M$, and by $r_\Min$ the smallest column norm in $M$.
As a corollary of \Cref{prop:balanced_midpoints}, we deduce:

\begin{corollary}
\label{cor:all_but_one}
Suppose that $M$ is a matrix in $\upR_d$. Then either $M$ is 3-balanced, or the following two statements hold:
\begin{itemize}
\item $C_\Min$ contains exactly one column, and
\item for any column $c$ in $C_\Mid$
\[
\frac{1}{3} r_\Max < |c|.
\]
\end{itemize}
\end{corollary}

\begin{proof}
If $3 r_\Min > r_\Max$, then $M$ is 3-balanced as required. 

So suppose that $3 r_\Min \leqslant r_\Max$.
For notational convenience, denote $c_i = \col_i(M)$.

Let $s$ be such that $|c_s| = r_\Max$.
Then for any $j$ with $c_j \in C_\Min$, we have $|c_{js}| = r_\Max + r_\Min$.

Suppose that $c_j$ and $c_k$ are distinct columns in $C_\Min$.
Then we obtain
\[
\frac{|c_{js}|}{|c_{jk}|} = \frac{|c_j|+ |c_s|}{|c_j| + |c_k|} = \frac{r_\Min + r_\Max}{2 r_\Min} \geqslant 
\frac{1}{2} + \frac{3}{2} = 2.
\]
But this contradicts \Cref{prop:balanced_midpoints}.
Thus, $C_\Min$ contains exactly one column.

Now suppose $c$ is a column in $C_\Mid$.
Again by \Cref{prop:balanced_midpoints}, we have 
\[
r_\Max + r_\Min < 2(|c| + r_\Min).
\] 
It follows that $r_\Max - r_\Min < 2 |c|$. 
Using $3 r_\Min \leqslant r_\Max $, we get
\[
\frac{2}{3} r_\Max \leqslant r_\Max - r_\Min <  2 |c|,
\]
giving the desired bound on any column in $C_\Mid$.
\qedhere
\end{proof}

\subsection{Counting balanced matrices in \texorpdfstring{$\upR_d$}{R}}

We use \Cref{prop:balanced_midpoints} to count balanced matrices in $\upR_d$. While the counting is straightforward, we get quantitative control over the balancing constant.

\begin{proposition}
\label{prop:balanced}
Suppose that $M$ is a matrix in $\upR_d$. Then at least $d$ of the $(d+1)$ matrices in the set $\{MA_1, \dotsc, MA_{d+1} \}$ are 4-balanced.
\end{proposition}

\begin{proof}
As usual, we denote $c_i = \col_i(M)$ and $c_{ij} = \col_{ij}(M)$ for every $i \neq j$.

Fix $1 \leqslant \delta \leqslant d + 1$ and set $M' = M A_\delta$. 

Define $c_i' = \col_i(M')$ and $c_{ij}' = \col_{ij}(M')$ for every $i \neq j$.
We denote the largest column norm of $M'$ by $r_\Max'$ and the smallest column norm of $M'$ by $r_\Min'$.

Note that, for every $i$,
\[
    c_i' = \begin{cases}
        c_i +  c_\delta & i \neq \delta \\
        c_\delta & i = \delta.
    \end{cases}
\]

Observe that $r'_\Min = |c_\delta|$. 
Choose $s$ so that $c_s$ attains the largest norm among columns distinct from $c_\delta$.
Then we have $r_\Max' = |c_s| + |c_\delta|$. 
Hence, $r_\Max' \leqslant r_\Max + |c_\delta|$.

It follows that 
\begin{equation}
\label{Eq: 4-balanced}
\frac{r'_\Max}{r'_\Min} \leqslant \frac{r_\Max + |c_\delta|}{|c_\delta|} = \frac{r_\Max}{|c_\delta|} + 1.
\end{equation}

By \Cref{cor:all_but_one}, either the matrix $M$ is 3-balanced; or $C_\Min$ contains exactly one column, and $r_\Max/ 3 < |c|$ for all columns in $C_\Mid$. In the first case, we have $r_\Max / r_\Min < 3$, so \Cref{Eq: 4-balanced} yields
\[
    \frac{r'_\Max}{r'_\Min} \leqslant \frac{r_\Max}{|c_\delta|} + 1 \leqslant \frac{r_\Max}{r_\Min} + 1 < 4.
\]

 Now suppose that $C_\Min$ contains exactly one element and $r_\Max/ 3 < |c|$ for all columns $c$ in $C_\Mid$.
We let $k$ be such that $C_\Min = \{c_k\}$. 

Suppose that $\delta \neq k$.
Then $c_\delta$ lies in $C_\Mid$ and hence $r_\Max/ 3 < |c_\delta|$.
From \Cref{Eq: 4-balanced}, we deduce that 
\[
\frac{r'_\Max}{r'_\Min} \leqslant \frac{r_\Max}{|c_\delta|} + 1 < 3 + 1 = 4.
\] 
It follows that $M A_\delta$ is $4$-balanced when $\delta \neq k$.
The proposition follows.
 \end{proof}

\begin{remark}
\label{r:balanced_switch}
Suppose that $M$ ends with $A_k$.
Then $c_k$ has the smallest column norm in $M$ and the proof of \Cref{prop:balanced} shows that $MA_\delta$ is 4-balanced when $\delta \neq k$. 
\end{remark}

\section{The Rauzy--Sierpiński homeomorphism along primitive faces}
\label{sec:Rauzy-Sierpiński_homeo_faces}

Suppose that $M'$ is a matrix in $\upR_d$ and suppose that $M = M' A_\delta$.
Then the vertices of the simplex
\[
    \Delta_{M} = \Prj M (\Delta_\delta) = \Prj M' \circ \Prj A_\delta (\Delta_\delta)
\]
are given by 
\[
v_{i} = \frac{c_{i\delta}'}{|c_{i\delta}'|},
\]
where $i \neq \delta$. 

Recall that $F_\delta \from \Delta^{d-1} \to \Delta_\delta$ is our fixed standard (isometric) identification.
Also, recall that we defined $p_{M} \from \Delta^{d-1} \to \Delta_{M}$ by $p_{M} = \Prj M \circ F_\delta$.

Similarly, we defined $a_{M} \from \Delta_\delta \to \Delta_{M}$ to be the affine map so that for $i \neq \delta$ we have $a_{M} (e_i) = v_i$.
We defined $\alpha_{M} \from \Delta^{d-1} \to \Delta_{M}$ by $\alpha_{M} = a_{M} \circ F_\delta$. 

Let $\upR_\delta$ be the submonoid given by 
\[
\upR_\delta = \{ W \in \upR_d \,:\, \Prj W(\Delta_\delta) \subset \Delta_\delta\}.
\] 
Note that 
\begin{itemize}
    \item $\upR_\delta$ is generated by $A_i$ with $i \neq \delta$, 
    \item the limit set of $\upR_\delta$ equals $\Delta_\delta \cap \frR_d$, and
    \item $F_\delta (\frR_{d-1}) = \Delta_\delta \cap \frR_d$.
\end{itemize}

For any $M$ in $\upR_d$ and for any $W$ in $\upR_\delta$, note that
\[
\Prj (MW) (\Delta_\delta) = \Prj M \circ \Prj W (\Delta_\delta) \subset \Prj M (\Delta_\delta).
\]
It follows that 
\begin{equation}
\label{Eq: restricted to faces}
\Delta_{M} \cap \frR_d = p_{M} (\frR_{d-1}).
\end{equation}
We thus deduce \Cref{eq: face compatibility} from the above fact.

Using \Cref{Eq: compatibility}, we have reduced \Cref{thm:main} to \Cref{thm: biLip}.

\section{Interpolations}
\label{sec: interpolations}

In \cite[Section 2.1.2]{Esp}, Espigule defines a natural interpolation between the Sierpiński and Rauzy gaskets for $d = 2$. A natural generalisation to $d \geqslant 2$ is the projective limit set $\frR_d^{(t)}$ of the monoid $\upR_d^{(t)}$ generated by the matrices $(A_i^{(t)})_{i=1}^{d+1}$, where $0 \leqslant t \leqslant 1$ and
\begin{equation}
\label{eq: generators for interpolation}
A^{(t)}_i (e_i) = (2-t) e_i \qquad \mbox{and} \qquad A^{(t)}_i (e_j) = e_j + e_i \text{ for $j \neq i$.}
\end{equation}
The projective limit set $\frR_d^{(t)}$ is the Sierpiński gasket at $t =0$ and the Rauzy gasket at $t =1$. 
These projective limit sets for every $d \geqslant 2$ were also considered by De Leo in \cite[Example 2.3]{DeL15} using the same generators $(A_i^{(t)})_{i = 1}^{d + 1}$ up to a single scalar factor.

When $d=1$, we may parameterise $\Delta^1$ by $[0,1]$ as $w \mapsto (1 - w)e_1 + w e_2$.
Since the generators $A_1^{(t)}$ and $A_2^{(t)}$ act, respectively, by
\[
\begin{bmatrix} 1 - w \\ w\end{bmatrix} \mapsto \begin{bmatrix} 2 - t - w(1 - t) \\ w \end{bmatrix}
\mbox{ and }
\begin{bmatrix} 1 - w \\ w\end{bmatrix} \mapsto \begin{bmatrix} 1 - w \\ 1 + (1 - t)w\end{bmatrix},
\]
we obtain the Möbius action on $[0,1]$ by the transformations
\[
g_1 (w) = \frac{w}{2 - t + tw}
\qquad \mbox{and} \qquad
g_2 (w) = \frac{1 + (1 - t)w}{2 - tw}.
\]
Note that $g_1([0,1]) = [0,1/2]$ and $g_2([0,1]) = [1/2,1]$. The inverses $g_1^{-1} \from [0,1/2] \to [0,1]$ and $g_2^{-1} \from [1/2,1] \to [0,1]$ are given by 
\[
g_1^{-1} (w) = \frac{(2-t)w}{1-tw}
\qquad \mbox{and} \qquad
g_2^{-1} (w) = \frac{2w - 1}{1- t + tw} .
\]
Let $\upi \from [0, 1] \to [0, 1]$ be the involution $\upi(w) = 1 - w$. 
Comparing the above maps with \cite[Equation (2.1)]{Deg-Iso-Kna}, note that $g_1^{-1}$ exactly equals their first map while $\upi \circ g_2^{-1}$ exactly equals their second. 
Hence, the inverses of both branches are $g_1$ and $g_2 \circ \upi$; compare this with \cite[Equations (2.3) and (2.4)]{Deg-Iso-Kna}.

Let $\calS$ be the image of $1/2$ under the monoid generated by $g_1$ and $g_2$. 
By symmetry, we have $\upi(\calS) = \calS$ and $g_1 = \upi \circ g_2 \circ \upi$. 
Hence, $\calS$ is also the image of $1/2$ under the monoid generated by $g_1$ and $g_2 \circ \upi$. 
Thus the above function $Q_1^{(t)}$ and the function $h_t$ in \cite[Lemma 3.1]{Deg-Iso-Kna} match at points of the generalised Farey tree $\calT(t)$.
Since these points are dense in $[0, 1]$ for $0 \leqslant t \leqslant 1$, it follows that $Q_1^{(t)}$ equals $h_t$ on the whole interval. 

We also obtain the description of $Q_1^{(t)}$ as the unique homeomorphism of $[0,1]$ satisfying $Q_1^{(t)}(0) = 0$, $Q_1^{(t)}(1) = 1$ and, for all neighbours $p/q < r/s$ in $\calT_n$ for some $n \in \NN$,
\[
\frac{Q_1^{(t)}(p/q) + Q_1^{(t)}(r/s)}{2} = \begin{cases}
    \displaystyle Q_1^{(t)}\left(\frac{p + (2 - t)^kr}{q + (2 - t)^ks}\right) & \rank(r/s) < \rank(p/q) \\
    \displaystyle Q_1^{(t)}\left(\frac{(2 - t)^kp + r}{(2 - t)^kq + s}\right) & \rank(p/q) < \rank(r/s),
\end{cases}
\]
where $k = |\rank(p/q) - \rank(r/s)| \geqslant 1$. Here, $p$, $q$, $r$ and $s$ are obtained by evaluating explicit polynomials with non-negative integer coefficients at $2 - t$, and the fractions $p/q$ and $r/s$ need not be irreducible. See \cite[Section 3]{Deg-Iso-Kna} for precise definitions and statements.

We return now to arbitrary dimension. 
We first show that the monoids $\upR_d^{(t)}$ are free using an easy ping-pong argument.

\begin{lemma}\label{lem: free}
    The monoid $\upR_d^{(t)}$ is free on the generators $(A_i^{(t)})_{i = 1}^{d + 1}$.
\end{lemma}

\begin{proof}
Let $\Delta^d_{>0}$ be the positive simplex, that is, the set of points 
$x = (w_1, \dotsc, w_{d+1} )$ of $\Delta^d$ such that all barycentric co-ordinates $w_i$ are positive. 

Writing $x$ as  $x = \sum_{i = 1}^{d + 1} w_i e_i$, we obtain 
    \[
        A_\delta^{(t)} x = \sum_{i = 1}^{d + 1} w_i A_\delta^{(t)} e_i = (2 - t)w_\delta e_\delta + \sum_{i \neq \delta} w_i(e_i + e_\delta) = \left((2 - t)w_\delta + \sum_{i \neq \delta} w_i\right)e_\delta + \sum_{i \neq \delta} w_i e_i.
    \]
Thus the $\delta$-th co-ordinate of $\Prj A_\delta^{(t)}x$ equals
    \[
        \left((2 - t)w_\delta + 2\sum_{i \neq \delta} w_i\right)^{-1} \cdot \left((2 - t)w_\delta + \sum_{i \neq \delta} w_i\right) > \frac{1}{2},
    \]
where the bound from below is obtained using $w_\delta > 0$. 
Since the barycentric co-ordinates of $\Prj A_\delta^{(t)}x$ add up to one, it follows that every other co-ordinate of $\Prj A_\delta^{(t)}x$ is less than a half.

Now suppose that $M$ is a matrix in $\upR_d^{(t)} - \{\Id\}$.
Suppose that $M$ can be written as $M = A_\delta^{(t)} M'$.
Thus $\Prj M = \Prj A_\delta^{(t)} \Prj M'$.

Since $M'$ is non-negative and invertible, it follows that $\Prj M' (\Delta^d_{>0})$ is contained in $\Delta^d_{>0}$. 
It follows that for any $x$ in $\Delta^d_{>0}$ the $\delta$-th co-ordinate of $\Prj M x = \Prj A_\delta^{(t)} \Prj M' x$ is strictly larger than $1/2$. 
Thus if $M$ can be expressed also as $M= A_\gamma^{(t)} M''$ then $\gamma = \delta$.

Since the generators are invertible, it follows by induction that any $M \in \upR_d^{(t)} - \{\Id\}$ is given by a unique word in the generators. 

Finally, $\Id$ is also singled out as the unique element of $\upR_d^{(t)}$ fixing the barycentre of $\Delta^d$. \qedhere
\end{proof}

Suppose that $M$ is a matrix in $\upR_d^{(t)}$. 
We follow the same notation as before, setting $c_i= \col_i (M)$ and $c_{ij} = \col_{ij} (M)$.
We consider $M = M' A^{(t)}_\delta$. 
We set $c_i' = \col_i (M')$ and $c'_{ij} = \col_{ij} (M')$.
Note that 
\begin{equation}
\label{eq: column changes}
c_i = \begin{cases}
        (2-t) c_\delta' & i = \delta \\
        c_i' + c_\delta' & i \neq \delta.
    \end{cases}    
\end{equation}

In the Sierpiński case (for $t=0$) we prove below that the matrices in $\upR^{(0)}_d$ never become unbalanced. 
There is no scaling distortion in the Sierpiński gasket.
\Cref{prop: columns are equal} reformulates this lack of distortion in the projective context.

\begin{proposition}
\label{prop: columns are equal}    
Suppose that $M$ is a matrix in $\upR^{(0)}_d$ with word length $n$, that is, 
$M = A^{(0)}_{i_1} \dotsc A^{(0)}_{i_n}$. 
Then the column norms satisfy
\begin{equation}
\label{eq: exact column norms}
|c_j| = 2^n,
\end{equation}
for all $1 \leqslant j \leqslant d+1$.
\end{proposition}

\begin{proof}
We induct on the word length.
By \Cref{eq: generators for interpolation}, the generators $A^{(0)}_i$ satisfy \Cref{eq: exact column norms}. 
Suppose that any matrix $M$ with word length $n$ satisfies \Cref{eq: exact column norms}.
Suppose that $M = M' A^{(0)}_\delta$.
By \Cref{eq: column changes}, we have $|c_\delta| = 2 |c_\delta'| = 2 \cdot 2^n = 2^{n+1}$ and $|c_i| = |c_i'| + |c_\delta'| = 2^n + 2^n = 2^{n+1}$.
Thus, the columns of $M$ also satisfy \Cref{eq: exact column norms}.
We conclude \Cref{prop: columns are equal} by induction.
\end{proof}

Let $M \in \upR_d^{(t)} - \{\Id\}$ be a matrix ending with the generator $A_\delta^{(t)}$. This generator is uniquely determined by the freeness of $\upR_d^{(t)}$ that we proved in \Cref{lem: free}. Recall that $\Delta_\delta$ is the face of $\Delta^d$ opposite the vertex $e_\delta$ and that $F_\delta \from \Delta^{d-1} \to \Delta_\delta$ is a fixed (isometric) identification between the $(d-1)$-simplex and $\Delta_\delta$.

We set $\Delta_M = \Prj M(\Delta_\delta)$. Moreover, we define several maps in analogy with the $t = 1$ case: the composition $p_M = p_{\delta,M} = \Prj M \circ F_\delta \from \Delta^{d-1} \to \Delta_M$, the affine map $a_M = a_{\delta,M} \from \Delta_\delta \to \Delta_M$ by $e_i \mapsto M e_i / |M e_i|$ for every $i \neq \delta$, and the composition $\alpha_M = \alpha_{\delta,M} = a_M \circ F_\delta \from \Delta^{d-1} \to \Delta_M$.

Let 
\[
L_t = \frac{2}{2-t}.
\]
We extend \Cref{thm: biLip} to the following theorem.

\begin{theorem}
\label{thm: biLip interpolation}    
If $0 < t \leqslant 1$ and $M \in \upR_d^{(t)} - \{\Id\}$, then the composition $p_M^{-1} \circ \alpha_M \from \Delta^{d-1} \to \Delta^{d-1}$ is a bi-Lipschitz diffeomorphism. More precisely,
\[
    \Lip(p_M^{-1} \circ \alpha_M) = \Lip(\alpha_M^{-1} \circ p_M) < L_t
\]
for the $\ell^1$ norm. Moreover, the supremum of these Lipschitz constants over $M \in \upR_d^{(t)} - \{\Id\}$ is $L_t$.

We also have 
\[
    \Dist(p_M^{-1} \circ \alpha_M) = \Dist(\alpha_M^{-1} \circ p_M) = \Lip(p_M^{-1} \circ \alpha_M)^d = \Lip(\alpha_M^{-1} \circ p_M)^d < L_t^d.
\]

Finally, if $M \in \upR_d^{(0)} - \{\Id\}$, then the map $p_M^{-1} \circ \alpha_M$ is the identity.
\end{theorem}

For $0 < t \leqslant 1$, this theorem rests on the following extension of \Cref{prop:balanced_midpoints} to the interpolation family.

\begin{proposition}
\label{prop: balanced_midpints for interpolations}
Let $0 < t \leqslant 1$. Suppose that $M$ is a matrix in $\upR_d^{(t)}$. 
Then the vectors 
\[
\{ \col_{ij}(M) \, : \, 1 \leqslant i, j \leqslant d+1 \mbox{ with } i \neq j \}
\]
are $L_t$-balanced.
\end{proposition}

\begin{proof}

The proof has the same inductive steps as \Cref{prop:balanced_midpoints}.
The base case with $M = A^{(t)}_i$ can be checked directly.

Suppose that the property is true for $M'$. 
We consider $M = M' A^{(t)}_\delta$.
By \Cref{eq: column changes}, we obtain
\begin{equation*}
c_{\delta j} = c_\delta + c_j = c_j' + (3-t) c_\delta' \qquad \mbox{and} \qquad c_{ij} = c_i + c_j = c_i' + c_j' + 2c_\delta'.
\end{equation*}

It follows that
\begin{equation}
    \label{Eq: columns interp}
    |c_{\delta j}| = |c_{\delta j}'| + (2 - t) |c_\delta'| \qquad \text{and} \qquad |c_{ij}| = |c_{ij}'| + 2|c_\delta'|,
\end{equation}
for any $i \neq j$ different from $\delta$. 

By \Cref{Eq: columns interp}, for any $i \neq j$ we obtain
\begin{equation}
\label{Eq: interpolation}    
|c_{ij}| \leqslant |c_{ij}'| + 2 |c_\delta'| \qquad \text{and} \qquad |c_{ij}| \geqslant |c_{ij}'| + (2 - t)|c_\delta'|,
\end{equation}
where we used $(2 - t)|c_\delta'| < 2|c_\delta'|$ to derive the first inequality.

Let $p = \max_{i \neq j} (|c_{ij}'| / |c_\delta'|)$ and $q = \min_{i \neq j} (|c_{ij}'| / |c_\delta'|)$.
By the inductive hypothesis, we have $p/q < L_t$. 
By \Cref{Eq: interpolation}, we obtain 
\[
    \max_{i \neq j} (|c_{ij}| / |c_\delta'|) \leqslant p + 2 \qquad \text{and} \qquad \min_{i \neq j} (|c_{ij}| / |c_\delta'|) \geqslant q + 2 - t.
\]

So it suffices to prove that 
\[
    \frac{p+2}{q+ 2 - t} < L_t.
\]
Note that $p/q < L_t$ implies $p+2 < L_t \cdot q + 2 = L_t(q + 2 - t)$. Thus the desired inequality holds, and so the proposition follows by induction. \qedhere
\end{proof}

For $0 \leqslant t \leqslant 1$, let
\[
K_t = \frac{2+t}{2-t}.
\]
Similar to \Cref{cor:all_but_one} we obtain the following corollary.

\begin{corollary}
\label{cor: all_but_one_interpolation}
Let $0 < t \leqslant 1$. A matrix $M$ in $\upR_d^{(t)}$ is $K_t$-balanced or the following statements hold.
\begin{itemize}
    \item $C_{\min}$ contains exactly one column, and
    \item for any column $c$ in $C_{\Mid}$
    \[
    r_{\max} < K_t |c|.
    \]
\end{itemize}
\end{corollary}

\begin{proof}
Suppose that $M$ is not $K_t$-balanced.

Let $s$ be such that $|c_s| = r_\Max$.
Suppose that $c_j$ and $c_k$ are distinct columns in $C_\Min$.
Then
\[
\frac{|c_{js}|}{|c_{jk}|} =  \frac{|c_j|+ |c_s|}{|c_j| + |c_k|} = \frac{r_\Min + r_\Max}{2 r_\Min} \geqslant \frac{1}{2} + \frac{K_t}{2} = \frac{2}{2-t} = L_t.
\]
But this contradicts \Cref{prop: balanced_midpints for interpolations}.

Now suppose that $c$ is a column in $C_\Mid$. 
By \Cref{prop: balanced_midpints for interpolations}, we obtain
\[
r_{\max} + r_{\min} < L_t (|c| + r_{\min}).
\]
This gives $r_{\max} - (L_t - 1) r_{\min} < L_t |c|$. 
Using $K_t r_{\min} \leqslant r_{\max}$, we obtain
\[
r_{\max} < K_t |c|,
\]
as desired.
\end{proof}

\begin{proposition}
\label{prop: balanced for interpolations}   Let $0 < t \leqslant 1$. Suppose that $M$ is a matrix in $\upR_d^{(t)}$. Then at least $d$ of the $(d+1)$ matrices in the set $\{ M A^{(t)}_1, \dotsc, M A^{(t)}_{d+1} \}$ are $2L_t$-balanced.
\end{proposition}

\begin{proof}
By \Cref{eq: column changes}, the columns $(c'_i)$ of $M' = M A^{(t)}_\delta$ satisfy 
\[
c'_\delta = (2-t) c_\delta \qquad \mbox{and } \qquad c'_i = c_i + c_\delta \qquad \mbox{for $i \neq \delta$}. 
\]

Let $r'_{\max}$ and $r_{\max}$ be the largest column norm for $M'$ and $M$ respectively.
Similarly, we have $r'_{\min}$ and $r_{\min}$.
Since $1 \leqslant (2-t) \leqslant 2$, it follows that
\[
r'_{\max} \leqslant r_{\max} + |c_\delta| \qquad \mbox{and } r'_{\min} \geqslant |c_\delta|.
\]
By \Cref{cor: all_but_one_interpolation}, the matrix $M$ is either $K_t$-balanced or $r_{\max} < K_t |c|$ for any column $c$ in $C_{\Mid}$.

Suppose that $M$ is $K_t$-balanced. 
Then
\[
\frac{r'_{\max}}{r'_{\min}} \leqslant \frac{r_{\max} + |c_\delta|}{|c_\delta|} < K_t + 1 = 2L_t.
\]

Suppose now that $M$ is not $K_t$-balanced.
If $c_\delta$ is not the smallest column in $M$ then
\[
\frac{r'_{\max}}{r'_{\min}} \leqslant \frac{r_{\max} + |c_\delta|}{|c_\delta|} < K_t + 1 = 2L_t,
\]
as required.
\end{proof}

\begin{remark}
\label{rem: larger_interpolation}
For numbers $\mathbf{t} = (t_i)_{i=1}^{d+1}$ such that $0 \leqslant t_i \leqslant 1$, we may consider a further $(d+1)$-parameter interpolation family generated by the matrices $(A^{(t_i)}_i)_{i=1}^{d+1}$ satisfying
\[
A_i^{(t_i)} (e_i) = (2-t_i) e_i \qquad \mbox{and} \qquad A_i^{(t_i)} (e_j) = e_j + e_i \mbox{ for } j \neq i.
\]
These generators are part of a family that De Leo also considers in \cite[Definition 2.1]{DeL15}.

The proofs of \Cref{prop: balanced_midpints for interpolations}, \Cref{cor: all_but_one_interpolation} and \Cref{prop: balanced for interpolations} rely only on the fact that $1 \leqslant (2-t) \leqslant 2$.
Hence, setting $t_{\Max} = \max\{t_1, \dotsc, t_{d+1}\}$ and assuming $t_{\Max} > 0$, these results then extend to this larger interpolation family with the constants as below:
\begin{align*}
    L_{\mathbf{t}} &= \max\{L_{t_1}, \dotsc, L_{t_{d+1}}\} = \frac{2}{2 - t_{\Max}} \\
    K_{\mathbf{t}} &= \max\{K_{t_1}, \dotsc, K_{t_{d+1}}\} = \frac{2 + t_{\Max}}{2 - t_{\Max}}.
\end{align*}
\end{remark}

\section{Proof of the main theorem} \label{sec: proof}

Finally, we prove \Cref{thm: biLip interpolation}.
\Cref{thm: biLip} is the special case for $t = 1$. 
We start by proving optimality of the constant $L_t$.

\begin{lemma} \label{lem: Lt optimal}
    Let $0 < t \leqslant 1$. For each integer $n \geqslant 1$ we define
    \[
        M_n = \left(A_1^{(t)}\right)^n \cdot A_{d + 1}^{(t)}.
    \]
    Then we have
    \[
        \lim_{n \to \infty} \Lip\left(p_{M_n}^{-1} \circ \alpha_{M_n}\right) = \lim_{n \to \infty} \Lip\left(\alpha_{M_n}^{-1} \circ p_{M_n}\right) = L_t = \frac{2}{2 - t}.
    \]
\end{lemma}

\begin{proof}
    We use the notation $c_i = \col_i(M_n)$.

        Let
    \[
        \alpha_n = \sum_{k = 0}^{n - 1}(2 - t)^k = \begin{cases}
            \displaystyle \frac{(2 - t)^n - 1}{1 - t} & t < 1 \\
            n & t = 1.
        \end{cases}
    \]

        By direct computation, we verify the following.
    \[
        \col_i\left(\left(A_1^{(t)}\right)^n\right) = \begin{cases}
            (2 - t)^n e_1 & i = 1 \\
            e_i + \alpha_n e_1 & i > 1.
        \end{cases}
    \]
    It follows that 
    \[
        c_i = \begin{cases}
            ((2 - t)^n +\alpha_n) e_1 + e_{d + 1} & i = 1 \\
            e_i + 2\alpha_n e_1 + e_{d + 1} & 2 \leqslant i \leqslant d \\
            (2 - t)e_{d + 1} + (2 - t) \alpha_n e_1 & i = d + 1.
        \end{cases}
    \]
        Thus the column norms satisfy
    \[
        |c_1| = (2 - t)^n + \alpha_n + 1 \qquad \text{and} \qquad |c_i| = 2\alpha_n + 2 \text{ for each $2 \leqslant i \leqslant d$}.
    \]
    In particular, fixing $\gamma \in \{2, \dotsc, d\}$ we get

    \[
        \min_{i \neq d+1} |c_i| = |c_1| \qquad \text{and} \qquad \max_{i \neq d+1} |c_i| = |c_\gamma|.
    \]

    Using \Cref{lem: Lipschitz constant} with $\delta = d + 1$, we deduce that
    \[
        \Lip\left(p_{M_n}^{-1} \circ \alpha_{M_n}\right) = \Lip\left(\alpha_{M_n}^{-1} \circ p_{M_n}\right) = \frac{|c_\gamma|}{|c_1|}.
    \]
    Now, we compute the limit as $n \to \infty$. If $t < 1$, we have
    \[
        \frac{|c_\gamma|}{|c_1|} = \frac{\displaystyle 2 \cdot \frac{1 - \frac{1}{(2 - t)^n}}{1 - t} + \frac{2}{(2 - t)^n}}{\displaystyle 1 + \frac{1 - \frac{1}{(2 - t)^n}}{1 - t} + \frac{1}{(2 - t)^n}} \to \frac{\displaystyle \frac{2}{1 - t}}{\displaystyle 1 + \frac{1}{1 - t}} = \frac{2}{2 - t} = L_t.
    \]

        On the other hand, if $t = 1$, we get
    \[
        \frac{|c_\gamma|}{|c_1|} = \frac{2n + 2}{n + 2} \to 2 = L_1.
    \]
\end{proof}

\begin{remark}
    Suppose $d = 2$. 
    Then the only possible value for $\gamma$ in the previous proof is $\gamma =2$. Now by \Cref{cor: Möbius}, we get that
    \[
        g_{M_n}(w) = \frac{w}{(1 - \rho_{M_n})w + \rho_{M_n}} \qquad \text{for} \qquad
        \rho_{M_n} = \frac{2\alpha_n + 2}{(2 - t)^n + \alpha_n + 1}.
    \]

        Taking $n \to \infty$, the previous proof shows that
    \[
        \rho_{M_n} \to \frac{2}{2 - t} = L_t.
    \]
    Hence, the sequence of Möbius maps $(g_{M_n})$ converges to $h \from [0, 1] \to [0, 1]$ given by
    \[
        h(w) = \frac{w}{(1 - L_t)w + L_t} = \frac{(2 - t)w}{2 - t w}.
    \]

        The distortion of $h$ is the (limiting) supremum of distortions that the map $Q_1^{(t)}$ can be subject to along primitive faces of the Rauzy gasket interpolations. 
    By the symmetry of the generators, other limit maps also achieve this Lipschitz constant, so $h$ is not singled out by this property. Moreover, there is no primitive face map that realises the distortion of $h$, as shown by the strict bound in \Cref{thm: biLip interpolation}.
\end{remark}

We finish with the proof of the main theorem.

\begin{proof}[Proof of \Cref{thm: biLip interpolation}]
    Let $M \in \upR_d^{(t)} - \{\Id\}$.
    
    Assume first that $0 < t \leqslant 1$ and write $M = M' A_\delta^{(t)}$ for some $\delta$. Write $c_i = \col_i(M)$ and $c_i' = \col_i(M')$ for each $i$.

        For $i \neq \delta$, we have that $\col_i(M) = c_\delta' + c_i'$. Using \Cref{prop: balanced_midpints for interpolations} and \Cref{lem: Lipschitz constant}, we get that 
    \[
        \Lip\left(\alpha_M^{-1} \circ p_M\right) = \Lip\left(p_M^{-1} \circ \alpha_M\right) = \frac{\max_{i \neq \delta} |c_i|}{\min_{i \neq \delta} |c_i|} = \frac{\max_{i \neq \delta} (|c_\delta'| + |c_i'|)}{\min_{i \neq \delta} (|c_\delta'| + |c_i'|)} < L_t.
    \]
    Further combining this with \Cref{lem: Lt optimal}, we obtain that $L_t$ is optimal.
    
    Now, \Cref{prop: balanced_midpints for interpolations} and \Cref{lem: distortion} show that
    \[
        \Dist\left(\alpha_M^{-1} \circ p_M\right) = \Dist\left(p_M^{-1} \circ \alpha_M\right) = \left(\frac{\max_{i \neq \delta} |c_i|}{\min_{i \neq \delta} |c_i|}\right)^d = \left(\frac{\max_{i \neq \delta} (|c_\delta'| + |c_i'|)}{\min_{i \neq \delta} (|c_\delta'| + |c_i'|)}\right)^d < L_t^d.
    \]
    
    Finally, \Cref{prop: columns are equal} together with \Cref{lem: formula_face_maps} shows that $p_M^{-1} \circ \alpha_M$ is the identity for every $M \in \upR_d^{(0)} - \{\Id\}$.
\end{proof}

\begin{remark}
The proof of \Cref{thm: biLip interpolation} relies on $1 \leqslant (2-t) \leqslant 2$.
Hence, \Cref{thm: biLip interpolation} extends to the larger interpolation family considered in \Cref{rem: larger_interpolation}.
\end{remark}

\subsection*{AI Disclosure} Claude Opus 5.5 was used for routine literature searches, proofreading, checking that the Arnoux--Starosta and Espigule homeomorphisms extend easily to $d \geqslant 3$ and assistance in generating the TikZ diagrams in \Cref{fig: Question Mark}. All mathematical ideas, arguments and original writing are solely the authors' own.

\sloppy\printbibliography

\end{document}